\documentclass{article}
\usepackage{amssymb}
\usepackage{eurosym}
\usepackage{epsfig}
\usepackage{amsmath}
\usepackage{amsfonts}
\usepackage{pgf,tikz}
\usepackage{enumerate}
\usepackage{mathrsfs}
\usepackage{cite}
\usepackage{subfigure}
\usepackage[colorlinks=true, linkcolor=black, citecolor=black, urlcolor=black]{hyperref}
\usepackage[top=2cm, bottom=2.5cm, left=2.5cm, right=2.5cm, headsep=1cm]{geometry}

\usepackage{pdfpages}
\usepackage{xcolor} 

\newtheorem{theorem}{\sc Theorem}[section]

\newtheorem{lemma}{\sc Lemma}[section]
\newtheorem{definition}{\sc Definition}[section]
\newtheorem{remark}{\sc Remark}[section]
\newtheorem{corollary}{\sc Corollary}[section]
\newtheorem{example}{\sc Example}[section]

\def\qed{\hbox to 0pt{}\hfill$\rlap{$\sqcap$}\sqcup$\medbreak}

\title{Metric--Topological Vectorial Fixed Point Theorems with a Monotone Contraction in Ordered Spaces and Applications}

\author{Laura Mª Fern\'andez--Pardo$\,^{1,2}$, Gennaro Infante$\, ^3$ and Giuseppe Antonio Veltri$\, ^4$} 

\date{}
\begin{document}
 \maketitle

\begin{center}  {\small $^1$ CITMAga, 15782, Santiago de Compostela, Spain.  \\
		 $^2$ Departamento de Estat\'{\i}stica, An\'alise Matem\'atica e Optimizaci\'on, Universidade de Santiago de Compostela, \\ 15782, Facultade de Matem\'aticas, Campus Vida, Santiago, Spain.\\ 
		 $^3$ Dipartimento di Matematica e Informatica, Universit\`a della Calabria, 87036 Arcavacata di Rende, Cosenza, Italy\\
		 $^4$ Dipartimento di Scienze Matematiche e Informatiche, Scienze
		 Fisiche e Scienze della Terra, Università di Messina, 98166 Messina, Italy\\
		  Email: laura.fernandez.pardo@usc.es; gennaro.infante@unical.it, giuseppe.veltri@studenti.unime.it}
\end{center}

\medbreak

\noindent {\it Abstract.} We develop new hybrid fixed point theorems in product spaces that combine topological fixed point results, such as Schauder's fixed point theorem and Krasnosel'ski\u{\i}'s compression--expansion theorem in cones, with order-restricted contractive conditions in partially ordered metric spaces with monotonicity in the sense of Nieto and Rodr\'{i}guez-L\'{o}pez. These results provide a more precise localization of the metric component compared to classical metric--topological hybrid theorems based on global contractivity, which originally motivated this line of research. We illustrate the applicability of the theory to systems of Hammerstein integral equations and related boundary value problems.

\medbreak


\medbreak


\section{Introduction}
The study of fixed points in product spaces has historically served as a powerful bridge between metric and topological methods. The pioneering work of Nadler~\cite{Nadler} showed that global fixed points can be obtained by exploiting different behaviors across the components of an operator. Specifically, he proved that if $(X,d_X)$ is a complete metric space and $Y$ is a topological space with the fixed point property, then every uniformly continuous mapping $T=(T_1,T_2):X\times Y\to X\times Y$ possesses a fixed point whenever it is contractive in its first component; that is, whenever the partial map $x\mapsto T_1(x,y)$ is a Banach contraction for every $y\in Y$. Later, Fora~\cite{Fora} demonstrated that this requirement can be relaxed considerably, showing that continuity together with local contractivity in the first variable is already sufficient.

Parallel to these developments, the analysis of nonlinear differential and integral equations exhibiting both dissipative and compact features stimulated the development of fixed point principles combining metric and topological methods. A seminal contribution in this direction was provided by Krasnosel'ski\u{\i}~\cite{Kras2}, who considered operators of the form $A+B$, where $A$ is a contraction and $B$ is a compact map. However, it was Avramescu~\cite{Avramescu} who reinterpreted this interaction within the framework of product spaces, revealing a natural connection between this result and the classical fixed point theorems of Banach and Schauder acting on different components~\cite{benedetti}. The heart of the proof in these hybrid results on product spaces is the following: the Banach contraction principle guarantees that, for each $y\in Y$, there exists a unique point $S(y)\in X$ such that $T_1(S(y),y)=S(y).$ This defines a mapping $S:Y\to X$, whose well-definedness and continuity follow directly from the global contractivity assumption and uniqueness. The problem is then reduced to finding a fixed point of the operator $H(y)=T_2(S(y),y)$ via the corresponding topological fixed point theorem, which in turn yields a global fixed point $(S(y^*),y^*)\in X\times Y$.

In this paper, we observe that Banach's contraction principle can also be combined with Krasnosel'ski\u{\i}'s compression--expansion fixed point theorem in cones~\cite{Kras, guolak}. One of the main advantages of this approach is that it allows the exclusion of the zero element as a possible fixed point. Moreover, it admits several equivalent formulations~\cite{guolak} and has been successfully extended to the setting of product spaces~\cite{PrecupFPT, PrecupSDC, JRL, LFP_JRL, LFP_JRL2}, where compressive and expansive behaviors can be combined in different components. It has also been used in conjunction with other topological fixed point results, such as Schauder's theorem~\cite{IMR}, as well as with multiplicity results, including the celebrated theorem of Leggett and Williams~\cite{LFP}.

Over the past decades, fixed point theory in partially ordered metric spaces $(X,\preceq_X,d_X)$, initiated by Ran and Reurings~\cite{ran} and subsequently developed by Nieto and Rodr\'{\i}guez-L\'opez~\cite{NR2005,NR2007}, has demonstrated that the contractive condition need only be imposed on comparable elements in order to ensure the existence of fixed points. This relaxation, however, generally comes at the expense of uniqueness. In this paper, we prove that the explicit construction of the operator $S$, which is fundamental for combining the classical Banach contraction principle with topological fixed point techniques, can still be carried out when the contractive condition is required only for related elements (in the sense of~\cite{NR2005,NR2007}) with monotonicity. Although global uniqueness can no longer be expected, by exploiting the constructive nature of the proofs in~\cite{NR2005,NR2007}, we obtain a rigorous and well-defined construction of the operator $S$. Moreover, the lack of global contractivity makes the proof of continuity considerably more delicate. Nevertheless, the order structure of the underlying space provides the necessary framework to establish continuity through suitable sequential continuity arguments. As a consequence, the hybridization of these results in product spaces with both Schauder's fixed point theorem (Theorem \ref{th3.1}) and Krasnosel'ski\u{\i}'s fixed point theorem in cones (Theorem \ref{th3.2}) becomes possible. Moreover, as a consequence, we are able to prove a modified version of Krasnosel'ski\u{\i}'s theorem for the sum of two operators, which is presented in Corollary~\ref{cor3.1}.

This hybridization offers significant mathematical advantages over classical global contractivity conditions. First, the contractivity requirement is substantially weaker, as it is imposed exclusively on related elements. Second, when the order-restricted contractive component is nondecreasing, the corresponding component of the obtained fixed point is localized in a set of the form $[\alpha)_X := \{x \in X : \alpha \preceq_X x\},$ where $\alpha \in X$ is the lower bound for $T_1$ provided by the corresponding Nieto and Rodríguez-López condition, rather than being distributed over the whole space $X$. On the other hand, when this component is nonincreasing, although the localization coincides with that obtained under global contractive conditions, it has the advantage of allowing the bounds for $T_1$ to be imposed from both below and above, whereas under the nondecreasing assumption a lower bound is required. 

Furthermore, the ordered structure of the space naturally motivates the combination of these metric results in ordered spaces with topological fixed point theorems based on monotonicity, such as those developed in~\cite{CC,CCI14,CI,FIP}. In this context, suitable additional monotonicity assumptions must be imposed on the order-restricted contractive component to overcome the inherent difficulty of not being able to apply the standard proof strategy directly (see Theorem \ref{th3.3}). Consequently, this article represents a novel confluence where the research line of the 1970s and 1980s on hybrid metric-topological results meets the extensive studied theory on metric fixed points in partially ordered spaces developed at the beginning of this century.

Finally, to demonstrate the applicability of the proposed hybrid fixed point theorems to systems of nonlinear differential and integral equations, we consider systems of Hammerstein integral equations. Consequently, we derive existence and localization results for second-order systems subject to Sturm--Liouville type boundary conditions. We complement this part with two illustrative examples, each admitting at least two solutions, which emphasize the non-comparability of the main results, namely Theorems~\ref{th2.2} and \ref{th3.2}.

\section{Preliminaries on hybrid theorems with a contractive component}

The first result in product spaces combining metric methods, through the \emph{Banach Contraction Principle}, with topological methods, via the \emph{Schauder Fixed Point Theorem}, dates back to 1970~\cite{Avramescu}. We next state this result under slightly milder assumptions. Since its proof can be found in~\cite{benedetti} and closely parallels that of the subsequent theorem, it is omitted.

\begin{theorem}
\emph{(Avramescu)}	Let $(X,d_X)$ be a complete metric space, $(Y,\|\cdot\|_Y)$ a normed space, $D\subset Y$ a closed convex subset and $T=(T_1,T_2):X\times D\to X\times D$ a continuous map.
	
	Assume that the following conditions are satisfied:
	\begin{enumerate}[(A)]
		\item There exists $L\in[0,1)$ such that $d_X(T_1(x,y), T_1(\bar x, y))\leq L d_X(x,\bar x)$ for all $x, \bar{x}\in X$ and $y\in D$.
		\item $T_2(X\times D)$ is a relatively compact subset of $Y$.
	\end{enumerate}
	Then, the operator has at least a fixed point in $X\times D$.
\end{theorem}

This result is closely related to the classical fixed point theorem of Krasnosel'ski\u{\i}~\cite{Kras2}, in which Banach and Schauder type conditions are combined through a decomposition of the operator as a sum $A+B$, where $A$ is contractive and $B$ is compact, rather than through the product-space setting considered here. The connection between both approaches is discussed in~\cite[Remark 2.1]{benedetti}.

Our first result is a hybrid fixed point theorem in product spaces combining the \emph{Banach Contraction Principle} with the classical \emph{Krasnosel'ski\u{\i} Compression--Expansion Fixed Point Theorem} in cones from 1960~\cite{Kras}. 

We recall some standard notions concerning cones in normed spaces. Let $(Y,\|\cdot\|_Y)$ be a normed linear space. A nonempty closed and convex set $P\subset Y$ is called a \emph{wedge} if $\lambda y\in P$ for all $y\in P$ and $ \lambda\ge 0$. A wedge $P$ is called a \emph{cone} if, moreover, $P\cap(-P)=\{0\}$. Any cone $P$ induces a partial order $\preceq_P$ on $Y$ defined by $y \preceq_P \bar{y}$ if and only if $\bar{y}-y \in P$ (the relation $y \succeq_P \bar{y}$ is introduced similarly). We write $y \prec_P \bar{y}$ whenever $y \preceq_P \bar{y}$ and $y\neq\bar{y}$. A cone $P$ is said to be \emph{normal} if there exists a constant $c>0$ such that $\|y\|_Y \le c\,\|\bar y\|_Y$ whenever $y,\bar y\in Y$ satisfy $0\preceq_P y\preceq_P \bar y$. Finally, a cone $P$ is called \emph{solid} if its interior is nonempty.

\begin{theorem}
	\label{th2.2}
	\emph{(Banach--Krasnosel'ski\u{\i})}	Let $(X,d_X)$ be a complete metric space, $(Y,\|\cdot\|_Y)$ a normed space, $P\subset Y$ a cone, and $U_1,U_2\subset P$ relatively open bounded sets such that $0\in U_1$ and $\overline{U}_1\subset U_2$. Let $T=(T_1,T_2):X\times\bigl(\overline{U}_2\setminus U_1\bigr) \to X\times P$ be a continuous map.
	
	Assume that the following conditions are satisfied:
	\begin{enumerate}[(A)]
		\item There exists $L\in[0,1)$ such that $d_X(T_1(x,y), T_1(\bar x, y))\leq L d_X(x,\bar x)$ for all $x, \bar{x}\in X$ and $y\in \overline{U}_2\setminus U_1$.
		\item $T_2\bigl(X\times \bigl(\overline{U}_2\setminus U_1\bigr)\bigr)$ is relatively compact in $Y$, and one of the following alternative conditions holds in the set $ X\times \bigl(\overline{U}_2\setminus U_1\bigr)$:
		\begin{enumerate}[(a)]
			\item $T_2(x,y)\npreceq_P y$ if $y\in\partial_P U_1$ and $T_2(x,y)\nsucceq_P y$ if $y\in\partial_P U_2$; 
			\item $T_2(x,y)\nsucceq_P y$ if $y\in\partial_P U_1$ and $T_2(x,y)\npreceq_P y$ if $y\in\partial_P U_2$.
		\end{enumerate}
	\end{enumerate}
	Then, the operator has, at least, a fixed point in $X\times {\bigl(U_2\setminus \overline{U}_1\bigr)}$.
\end{theorem}

{\bf Proof.}  For each $y \in \overline{U}_2\setminus U_1$, using condition (A), we may apply Banach's contraction principle to $ T_1( \cdot, y) : X \to X $. Hence there exists a unique element $ S(y) \in X $ such that  $T_1(S(y),y)=S(y)$.

The mapping $ S :  \overline{U}_2\setminus U_1\to  X$ is continuous. Indeed, for two arbitrary elements $y, \bar y \in  \overline{U}_2\setminus U_1$ we have  
\[\begin{aligned}
d_X\bigl(S(y),S(\bar y)\bigr)&= d_X\bigl(T_1(S(y), y), T_1(S(\bar{y}), \bar{y})\bigr)\\
&\leq d_X\bigl(T_1(S(y), y), T_1(S(\bar{y}), y)\bigr)+d_X\bigl(T_1(S(\bar y), y), T_1(S(\bar{y}), \bar{y})\bigr)\\
&\leq L d_X\bigl(S(y),S(\bar y)\bigr)+d_X\bigl(T_1(S(\bar y), y), T_1(S(\bar{y}), \bar{y})\bigr).
\end{aligned}\]
Hence 
\begin{equation}
	\label{eq2.1}
	d_X\bigl(S(y), S(\bar y)\bigr) \leq \frac{1}{1 - L} d_X\bigl(T_1(S(\bar y), y), T_1(S(\bar y), \bar y)\bigr),\ \text{for all}\ y, \bar y \in  \overline{U}_2\setminus U_1.
\end{equation}  
For a fixed $\bar y \in \overline{U}_2\setminus U_1$, since $T_1(S(\bar y), \cdot)$ is continuous, it follows immediately from \eqref{eq2.1} that $S$ is continuous at $\bar y$, as claimed.

Now we look at the composed mapping $T_2(S(\cdot), \cdot):  \bigl(\overline{U}_2\setminus U_1\bigr)\to P$. Clearly, it is continuous since it is a composition of two continuous mappings. In addition, since $T_2\bigl(X\times \bigl(\overline{U}_2\setminus U_1\bigr)\bigr)$ is a relatively compact subset of $Y$, then it is a compact operator.  

Moreover, because of condition $(B)$ (assume, for instance, $(a)$, the other case is analogous) we have  
\[T_2(S(y),y) \npreceq_P y \, \text{ if }  y\in \partial_PU_1 \quad \text{and} \quad T_2(S(y),y) \nsucceq_P y \, \text{ if } y\in \partial_PU_2.\]  
Thus, Krasnosel'ski\u{\i}'s fixed point theorem~\cite[Theorem 2.3.3]{guolak} applies to $T_2(S(\cdot), \cdot)$ and guarantees the existence of a point $y^\star\in\overline{U}_2\setminus U_1$ with $T_2(S(y^\star), y^\star)=y^\star$.

Finally, letting $x^\star=S(y^\star)$, we have $T_1(x^\star, y^\star)=x^\star$ and $T_2(x^\star, y^\star)=y^\star$, that is, $(x^\star, y^\star)\in X\times  \bigl(\overline{U}_2\setminus U_1\bigr)$ is a fixed point of $T$.
 \qed
 
 \begin{remark}
 	\label{re2.1}
 	\begin{enumerate}[$(i)$]
 		\item Under the hypotheses of Theorem \ref{th2.2}, the second component of the fixed point is nonzero since it is located in  $U_2\setminus \overline{U}_1$ and $0\in U_1$.
 		\item Under condition $(B)$--$(a)$ in Theorem \ref{th2.2}, the second component is called compressive. Likewise, if instead it fulfills condition $(B)$--$(b)$, it is said to be expansive. 
 			\item Multiplicity results can be easily derived from Theorem \ref{th2.2}. Indeed, under the context of Theorem \ref{th2.2}, assume that $0\in U_2$ and let $U_3\subset P$ be a relatively open bounded set such that $\overline{U}_2\subset U_3$. Let $T=(T_1,T_2):X\times\bigl(\overline{U}_3\setminus U_1\bigr) \to X\times P$ be a continuous map. Assume that the following conditions are satisfied:
 		\begin{enumerate}[(A)]
 			\item There exists $L\in[0,1)$ such that $d_X(T_1(x,y), T_1(\bar x, y))\leq L d_X(x,\bar x)$ for $x, \bar{x}\in X$ and $y\in \overline{U}_3\setminus U_1$.
 			\item $T_2\bigl(X\times \bigl(\overline{U}_3\setminus U_1\bigr)\bigr)$ is relatively compact in $Y$, and for each $(x,y)\in X\times \bigl(\overline{U}_3\setminus U_1\bigr)$ holds:
 			\[ T_2(x,y)\npreceq_P y \text{ if } y\in\partial_P U_1,\, T_2(x,y)\nsucceq_P y \text{ if } y\in\partial_P U_2 \text{ and } T_2(x,y)\npreceq_P y \text{ if } y\in\partial_P U_3.\]
 		\end{enumerate}
 		By applying Theorem~\ref{th2.2} first on $\overline{U}_2\setminus U_1$ under condition $(B)$--$(a)$ and then on $\overline{U}_3\setminus U_2$ under condition $(B)$--$(b)$, we conclude that $T$ admits at least two distinct fixed points, one in $X\times\bigl(U_2\setminus\overline{U}_1\bigr)$ and another in $X\times\bigl(U_3\setminus\overline{U}_2\bigr)$. Let $(\bar{x},\bar{y})$ and $(x^\star,y^\star)$ be such fixed points with $\bar{y}\in U_2\setminus \overline{U}_1$ and $	y^\star\in U_3\setminus \overline{U}_2$.
 		Then $\bar{x}=S(\bar{y})$ is the unique point satisfying $T_1(S(\bar{y}),\bar{y})=S(\bar{y})$, and $x^\star=S(y^\star)$ is the unique point satisfying $	T_1(S(y^\star),y^\star)=S(y^\star)$. However, this uniqueness is only with respect to the corresponding values of $\bar{y}$ and $y^\star$; in general, $S(\bar{y}) \neq S(y^\star)$.
 	
 		\item A different formulation of Krasnosel'ski\u{\i}'s fixed point theorem in cones, expressed in terms of norm-type conditions, can be found in~\cite{guolak}. The corresponding result is commonly known as the Krasnosel'ski\u{\i}--Guo fixed point theorem. Accordingly, Theorem~\ref{th2.2} remains valid with the fixed point located in $X\times \bigl(\overline{U}_2\setminus U_1\bigr)$ if conditions $(a)$ and $(b)$ are replaced by their Krasnosel'ski\u{\i}--Guo counterparts:
 		\begin{enumerate}[$(a^\star)$]
 			\item $\|T_2(x,y)\|_Y \geq \|y\|_Y$ if $y \in \partial_P U_1$ and $\|T_2(x,y)\|_Y \leq \|y\|_Y$ if $y \in \partial_P U_2$;
 			\item $\|T_2(x,y)\|_Y \leq \|y\|_Y$ if $y \in \partial_P U_1$ and $\|T_2(x,y)\|_Y \geq \|y\|_Y$ if $y \in \partial_P U_2$.
 		\end{enumerate}
 	Another well-known formulation, see for example~\cite{Deimling}, of this result is the homotopic version. In this setting, conditions $(a)$ and $(b)$ in Theorem \ref{th2.2} can be replaced by the following: for some $h_2 \in P \setminus \{0\}$,
 	\begin{enumerate}[$(a^\dagger)$]
 		\item $y - T_2(x,y) \neq \mu h_2$ if $y \in \partial_P U_1$ and $\mu > 0$, and $T_2(x,y) \neq \lambda y$ if $y \in \partial_P U_2$ and $\lambda > 1$;
 		\item $T_2(x,y) \neq \lambda y$ if $y \in \partial_P U_1$ and $\lambda > 1$, and $y - T_2(x,y) \neq \mu h_2$ if $y \in \partial_P U_2$ and $\mu > 0$.
 	\end{enumerate}
 	\end{enumerate}
 \end{remark}

\section{Main results}

\subsection{Hybrid fixed point theorems with a nondecreasing order-restrictive contractive component}

\label{sec3.1}

To simplify the presentation, we introduce the following terminology. We say that the first component of an operator defined on a product space exhibits a \emph{nondecreasing order-restrictive contractive behaviour} whenever it satisfies the hypotheses of the main results in~\cite{NR2005}. More precisely, we state the following definition.

Throughout Section~3 the partial order $\preceq_X$ on $X$ is assumed to be \emph{closed}, i.e. whenever $x_n\preceq_X z_n$ for all $n$, $x_n\to x$ and $z_n\to z$ in $X$, then $x\preceq_X z$.

\begin{definition}
	\label{def3.1}
Let $(X,\preceq_X,d_X)$ be a partially ordered complete metric space and let $(Y,d_Y)$ be a metric space. Let $T=(T_1,T_2):X\times Y\to X\times Y$ be a continuous mapping, let $\Omega\subset Y$, and let $\alpha\in X$.

We say that the first component $T_1$ is a \emph{uniformly order-restrictive nondecreasing contraction on $\Omega$ with respect to $\alpha$} if the following conditions are satisfied:
\begin{enumerate}[$(\mathcal{C}_1)$]
	\item $T_1(x,y)\preceq_X T_1(\bar x, y)$ for all $y\in \Omega$ and all $x,\bar x\in X$ with
	$\alpha\preceq_X x\preceq_X \bar x$.
	
	\item There exists $L\in[0,1)$ such that
	\[
	d_X\bigl(T_1(x,y),T_1(\bar x, y)\bigr)
	\le L\, d_X(x,\bar x), \, \text{	for all $y\in \Omega$ and $x,\bar x\in X$ satisfying
		$\alpha\preceq_X x\preceq_X \bar x$.}
	\]
	\item $	\alpha \preceq_X T_1(\alpha, y),$ for all $y\in \Omega$.
\end{enumerate}
\end{definition}

\begin{remark}
In the above definition, the assumptions appearing in the results of~\cite{NR2005,NR2007} are imposed on the first component of an operator $T=(T_1,T_2):X\times Y \to X\times Y$ uniformly with respect to the second variable on a set $\Omega\subset Y$, although in a weaker form. Indeed, condition $(\mathcal{C}_2)$ is not globally contractive: it only requires contractivity for comparable elements, and moreover only within the order interval $[\alpha)_X:=\{x\in X:\alpha\preceq_X x\}$. Likewise, condition $(\mathcal{C}_1)$ requires that, for every $y\in\Omega$, the map $T_1(\cdot,y)$ be nondecreasing on $[\alpha)_X$, rather than on the whole space $X$.
\end{remark}

The following lemma establishes the existence of the essential map for the derivation of the hybrid results.
\begin{lemma}
	\label{le3.1}
Let $(X,\preceq_X,d_X)$ be a partially ordered complete metric space with closed order, let $(Y,d_Y)$ be a metric space, $\Omega \subset Y$ and let $T_1:X\times \Omega\to X$ be a continuous mapping. Assume that there exist $\Omega\subset Y$ and $\alpha\in X$ for which $T_1$ is a uniformly order-restrictive nondecreasing contraction on $\Omega$ with respect to $\alpha$.
	
Then there exists a continuous map $S:\Omega\to X$ such that, for all $y\in \Omega$,
the point $S(y)$ is a fixed point of the map $T_1(\cdot, y)$; that is, $T_1(S(y), y)=S(y)$.
\end{lemma}

\noindent
{\bf Proof.} For each $y\in \Omega$, consider the sequence $\{x_n(y)\}_{n\in\mathbb{N}\cup\{0\}}$ defined recursively by
\begin{equation}
	\label{eq3.2}
	\begin{cases}
		x_0(y)=\alpha,\\[1ex]
		x_n(y)=T_1\bigl(x_{n-1}(y), y\bigr), \qquad n\in\mathbb{N}.
	\end{cases}
\end{equation}
Uniform monotonicity of $T_1$ in the first variable, uniform with respect to $y \in \Omega$ and ensured by condition $(\mathcal{C}_1)$, together with $(\mathcal{C}_3)$, yields $\alpha = x_0(y)\preceq_X x_n(y)\preceq_X x_{n+1}(y)$, for all $n\in \mathbb{N}$ and $y\in \Omega$.
In particular, all the terms of the sequence $\{x_n(y)\}_{n\in\mathbb{N}\cup\{0\}}$ are pairwise comparable, and the sequence is nondecreasing.

Then, using condition $(\mathcal{C}_2)$ together with the definition of the sequence, we obtain
\[
d_X\bigl(x_{n+1}(y), x_n(y)\bigr)
= d_X\bigl(T_1(x_n(y),y), T_1(x_{n-1}(y),y)\bigr)
\le L\, d_X\bigl(x_n(y), x_{n-1}(y)\bigr),
\quad n\in\mathbb{N}.
\]
By iterating this inequality, we immediately deduce that
\[
d_X\bigl(x_{n+1}(y), x_n(y)\bigr)
\le L^n\, d_X\bigl(x_1(y), x_0(y)\bigr)=L^n\, d_X\bigl(T_1(\alpha,y), \alpha\bigr),
\quad n\in\mathbb{N}.
\]

From these estimates, we now derive an upper bound for the distance between two arbitrary terms of the sequence by using the triangle inequality. Indeed, for $m,n\in\mathbb{N}$ with $m>n$, we have
\begin{equation}
	\label{eq3.3}
\begin{aligned}
d_X\bigl(x_m(y), x_n(y)\bigr)
&\le \sum_{k=n}^{m-1} d_X\bigl(x_{k+1}(y), x_k(y)\bigr)\\
&\leq \sum_{k=n}^{m-1} L^k d_X\bigl(T_1(\alpha,y), \alpha\bigr)=\frac{L^n-L^m}{1-L} d_X\bigl(T_1(\alpha,y), \alpha\bigr)\leq \frac{L^n}{1-L} d_X\bigl(T_1(\alpha,y), \alpha\bigr).
\end{aligned}
\end{equation}

The right-hand side in \eqref{eq3.3} tends to zero as $n\to\infty$. This implies that, for each fixed $y\in \Omega$, $\{x_n(y)\}_{n\in \mathbb{N}\cup\{0\}}$ is a Cauchy sequence in the complete metric space $X$. Thus, we conclude that there exists a point $S(y)\in X$ which is the limit of the sequence $\{x_n(y)\}_{n\in \mathbb{N}\cup\{0\}}$. That is,
\[
S(y):=\lim_{n\to\infty} x_n(y).
\]
Moreover, by taking the limit $m\to \infty$ in \eqref{eq3.3} we obtain for each $y\in \Omega$ and $n\in\mathbb{N}$ the relation
\begin{equation}
	\label{eq3.4}
	d_X\bigl(S(y), x_n(y)\bigr)\leq \frac{L^n}{1-L} d_X\bigl(T_1(\alpha,y), \alpha\bigr).
\end{equation}
We now establish the continuity of $S$. Since both $\Omega$ and $X$ are metric spaces, it is enough to verify that $S$ is sequentially continuous. To this end, let $y_0\in \Omega$ and let $\{y_k\}_{k\in\mathbb N}\subset \Omega$ be a sequence converging to $y_0$ as $k\to\infty$. We shall prove that the sequence $\{S(y_k)\}_{k\in\mathbb{N}}$ converges to $S(y_0)$ as $k\to\infty$.

Fix $\varepsilon>0$. By the continuity of $T_1(\alpha, \cdot)$, the real-valued function $d_X\bigl(T_1(\alpha, \cdot),\alpha\bigr)$ is continuous at $y_0$. Consequently, there exist a neighbourhood $\mathcal U_{y_0}$ of $y_0$ and a constant $M_{y_0}>0$ such that
\[
\sup_{y\in\mathcal U_{y_0}}
d_X\bigl(T_1(\alpha,y),\alpha\bigr)
\le M_{y_0}.
\]
We now fix $N\in\mathbb N$ sufficiently large so that
\begin{equation*}
\frac{L^N}{1-L}\,M_{y_0}<\frac{\varepsilon}{3}.
\end{equation*}
Combining \eqref{eq3.4} with the definition of $M_{y_0}$ and the choice of $N$,  for every $y\in\mathcal U_{y_0}$, we obtain that
\begin{equation*}
d_X\bigl(S(y),x_N(y)\bigr)
\le
\frac{L^N}{1-L}
d_X\bigl(T_1(\alpha,y),\alpha\bigr)
\le
\frac{L^N}{1-L}M_{y_0}
<
\frac{\varepsilon}{3}.
\end{equation*}
Thus, the $N$-th iterate $x_N$ approximates $S$ uniformly on $\mathcal U_{y_0}$.

On the other hand, since $x_N:\Omega\to X$ is continuous and $\{y_k\}_{k\in\mathbb{N}}$ converges to $y_0$, there exists $\widetilde{k}\in\mathbb N$ such that, for $k\geq\tilde{k}$ we have $y_k\in\mathcal U_{y_0}$ and
\[
d_X\bigl(x_N(y_k),x_N(y_0)\bigr)
<
\frac{\varepsilon}{3}.
\]
Combining the previous estimates, we conclude that, for every $k \ge \widetilde{k}$, we have
\[
d_X\bigl(S(y_k),S(y_0)\bigr)
\le
d_X\bigl(S(y_k),x_N(y_k)\bigr)
+d_X\bigl(x_N(y_k),x_N(y_0)\bigr)
+d_X\bigl(x_N(y_0),S(y_0)\bigr)\\
<
\frac{\varepsilon}{3}
+\frac{\varepsilon}{3}
+\frac{\varepsilon}{3}
=
\varepsilon,
\]
which shows that $S$ is sequentially continuous, and the proof of continuity is complete.

Finally, we show that $S(y)$ is a fixed point of $T_1(\cdot, y)$. Substituting the recursive definition of the sequence $\{x_n(y)\}_{n\in\mathbb{N}\cup\{0\}}$ given in \eqref{eq3.2} into estimate \eqref{eq3.4}, we obtain that
\[
d_X\bigl(S(y), T_1(x_{n-1}(y), y)\bigr)
\le
\frac{L^n}{1-L}\, d_X\bigl(T_1(\alpha, y),\alpha\bigr), \quad n\in\mathbb{N}.
\]
Passing to the limit and using the continuity of $T_1(\cdot, y)$, we deduce that $d_X\bigl(S(y), T_1(S(y),y)\bigr)=0$, which implies $T_1(S(y),y)=S(y)$. \qed

\begin{remark}
	\label{re3.1}
Observe that, under the assumptions of the previous Lemma, we have $\alpha \preceq_X S(y)$ for every $y \in \Omega$. Indeed, for each fixed $y \in \Omega$, the sequence $\{x_n(y)\}_{n\in\mathbb{N}\cup\{0\}}$ is nondecreasing and starts at $x_0(y)=\alpha$. Therefore, $\alpha \preceq_X x_n(y)$ for all $n \in \mathbb{N}$. Passing to the limit, we obtain $\alpha \preceq_X S(y)$, and hence $S(y) \in [\alpha)_X$ for all $y \in \Omega$.
\end{remark}

Our first result combines a nondecreasing order-preserving contraction with a Schauder-type compactness condition, and it is stated as follows.

\begin{theorem}
	\label{th3.1}
	\emph{(Hybrid Schauder--nondecreasing order-restricted contraction)} Let $(X,\preceq_X,d_X)$ be a partially ordered complete metric space with closed order, $(Y,\|\cdot\|_Y)$ a normed linear space and $D\subset Y$ a nonempty closed convex subset. Fix $\alpha\in X$ and consider a continuous mapping $T=(T_1,T_2):X\times D\to X\times D$.
	
	Assume that the following conditions are satisfied:
	\begin{enumerate}[(A)]
		\item $T_1$ is a uniformly order-restrictive nondecreasing contraction on $D$ with respect to $\alpha$.
		\item $T_2(X\times D)$ is a relatively compact subset of $Y$.
	\end{enumerate}
	Then, the operator $T$ has at least a fixed point in $[\alpha)_X \times D$.
\end{theorem}

{\bf Proof.} By Lemma \ref{le3.1}, condition $(A)$ ensures the existence of a continuous mapping $S:D\to X$ satisfying $T_1(S(y),y)=S(y)$ for all $y\in D$.

Consider now the operator $T_2(S(\cdot), \cdot): D\to D$. Since both $S$ and $T_2$ are continuous, this operator is continuous. Moreover, assumption $(B)$ implies that its image is relatively compact in $D$. Therefore, Schauder's fixed point theorem yields a point $y^*\in D$ such that $T_2(S(y^*),y^*)=y^*$.

Defining $x^*:=S(y^*)$, it follows from the definition of $S$ that $T_1(x^*,y^*)=x^*$.  Combining this identity with the previous one, we obtain $T_2(x^*,y^*)=y^*$. Moreover Remark \ref{re3.1} establishes that $x^*\in [\alpha)_X$. Hence, $(x^*,y^*)\in [\alpha)_X \times D$ is a fixed point of $T$. \qed

Observe that Theorem \ref{th3.1}, similarly to Avramescu's result, yields the following extension of the classical Krasnosel'ski\u{\i} fixed point theorem for the sum of two operators.

 \begin{corollary}
		\label{cor3.1}
	Let $(X, \|\cdot\|)$ be a Banach space partially ordered by a cone $P\subset X$, and let $\tilde{D} \subset X$ be a nonempty closed and convex subset. Assume that:
	\begin{itemize}
		\item[(i)] there exist $L \in [0,1)$ and $\alpha \in \tilde{D}$ such that $A : \tilde{D} \to X$ is a continuous nondecreasing map in $[\alpha)_{\tilde{D}}$, and
		\[
		\|A(x) - A(\bar{x})\| \le L \|x - \bar{x}\| \quad \text{for all } x, \bar{x} \in \tilde{D} \text{ with } \alpha \preceq_P x \preceq_P \bar{x},  \text{ and } \alpha\preceq_P A(\alpha);
		\]
		\item[(ii)] $B : \tilde{D} \to P$ is continuous and $B(\tilde{D})$ is relatively compact;
		\item[(iii)] $A(x) + B(y) \in \tilde{D}$ for all $x, y \in \tilde{D}$.
	\end{itemize}
	Then the operator $A + B$ has at least one fixed point in $[\alpha)_{\tilde{D}}$.
\end{corollary}

{\bf Proof.} Condition \emph{(iii)} guarantees that $A(x)+y\in\tilde D$ for all $x\in\tilde D$ and $y\in D:=\overline{\operatorname{conv}}(B(\tilde D))$. Moreover, by Mazur's theorem, $D$ is compact and convex. Since $\preceq_P$ is induced by the cone $P$, the cone is precisely $X_+ = \{x \in X : 0 \preceq_P x\}$; hence $D \subset P$ (because $B(\tilde{D}) \subset P$ and $P$ is closed and convex), which means that $0 \preceq_P y$ for every $y \in D$.

Define the continuous map $T = (T_1, T_2) : \tilde{D} \times D \to \tilde{D} \times D$ by $T_1(x,y) = A(x) + y$ and $T_2(x,y) = B(x)$. For every $y \in D$, $0 \preceq_P y$ yields $\alpha \preceq_P A(\alpha) \preceq_P A(\alpha) + y = T_1(\alpha, y)$, giving $(\mathcal{C}_3)$, while $(\mathcal{C}_1)$ and $(\mathcal{C}_2)$ follow directly from (i) by translation invariance of $\preceq_P$ and $\|\cdot\|$.
	
Finally, $T_2(\tilde{D} \times D) = B(\tilde{D})$ is relatively compact in $X$ by (ii). Hence, Theorem~\ref{th3.1} applies with $X:=\tilde D$ (complete, being closed in a Banach space) and $D$, and yields a fixed point $(x^*, y^*) \in [\alpha)_{\tilde{D}} \times D$ of $T$, so $x^* = A(x^*) + B(x^*) \in [\alpha)_{\tilde{D}} \subset \tilde{D}$. \qed

It is clear that Krasnosel'ski\u{\i}'s compression-expansion theorem in cones can also be combined with a nondecreasing order-preserving contraction. We state the corresponding result below without proof, since it follows directly from Lemma \ref{le3.1} as in the proof of Theorem \ref{th2.2}.

\begin{theorem}
	\label{th3.2}
	\emph{(Hybrid Krasnosel'ski\u{\i}--nondecreasing order-restricted contraction)} Let $(X,\preceq_X,d_X)$ be a partially ordered complete metric space with closed order, $(Y,\|\cdot\|_Y)$ a normed linear space, $P\subset Y$ a cone, and $U_1,U_2\subset P$ relatively open bounded sets such that $0\in U_1$ and $\overline{U}_1\subset U_2$. Fix $\alpha\in X$ and consider a continuous mapping $T=(T_1,T_2):X\times\bigl(\overline{U}_2\setminus U_1\bigr) \to X\times P$.
	
	Assume that the following conditions are satisfied:
	\begin{enumerate}[(A)]
		\item $T_1$ is a uniformly order-restrictive nondecreasing contraction on $\overline{U}_2\setminus U_1$ with respect to $\alpha$.
		\item $T_2\bigl(X\times \bigl(\overline{U}_2\setminus U_1\bigr)\bigr)$ is relatively compact in $Y$, and one of the following alternative conditions holds in the set $ X\times \bigl(\overline{U}_2\setminus U_1\bigr)$:
		\begin{enumerate}[(a)]
			\item $T_2(x,y)\npreceq_P y$ if $y\in\partial_P U_1$ and $T_2(x,y)\nsucceq_P y$ if $y\in\partial_P U_2$; 
			\item $T_2(x,y)\nsucceq_P y$ if $y\in\partial_P U_1$ and $T_2(x,y)\npreceq_P y$ if $y\in\partial_P U_2$.
		\end{enumerate}
	\end{enumerate}
	Then, the operator $T$ has at least a fixed point in $[\alpha)_X\times \bigl(U_2\setminus \overline{U}_1\bigr)$.
\end{theorem}

\begin{remark}
	\begin{enumerate}[(i)]
		\item Note that Theorems \ref{th3.1} and \ref{th3.2} provide a sharper (one-sided) localization of the first component of the fixed point, namely in $[\alpha)_X$, than Avramescu's theorem and Theorem \ref{th2.2}, respectively; however, the hypotheses are not comparable (they require in addition $(\mathcal C_1)$ and $(\mathcal C_3)$, but ask contractivity only on $[\alpha)_X$), so one result does not contain the other.
		\item Under the hypotheses of Theorem \ref{th3.2}, assume in addition that $X$ is a normed space and $0\prec_X \alpha$. Then the fixed point $(\bar{x},\bar{y})\in [\alpha)_X\times \bigl(U_2\setminus \overline{U}_1\bigr)$ of the operator $T$ is a \emph{coexistence fixed point}, that is, a fixed point whose components are both nonzero. 
		\item Of course, conditions $(a)$--$(b)$ in Theorem \ref{th3.2} can be replaced by either Krasnosel'ski\u{\i}--Guo-type conditions or homotopic conditions, namely $(a^\star)$--$(b^\star)$ and $(a^\dagger)$--$(b^\dagger)$, respectively, in Remark \ref{re2.1} (iv).
	\end{enumerate}
\end{remark}

At this point, we have seen that classical results such as Schauder's fixed point theorem and Krasnosel'ski\u{\i}'s theorem in cones can be hybridized with a nondecreasing order-preserving contraction. In contrast, combining this approach with topological fixed point results in cones under monotonicity assumptions, as those found in~\cite{CC, CCI14, CI, FIP}, does not seem possible without additional conditions ensuring that the mapping $S$ provided by Lemma \ref{le3.1} preserves the order. Nevertheless, such a hybridization becomes feasible under suitable additional monotonicity assumptions on the first component, as shown below.

\begin{theorem}
	\label{th3.3}
Let $(X,\preceq_X,d_X)$ be a partially ordered complete metric space with closed order, $(Y,\|\cdot\|_Y)$ a normed linear space, $P\subset Y$ a normal cone with normal constant $d\geq 1$. Fix $\alpha\in X$ and for $\rho>0$ consider a continuous mapping $T=(T_1,T_2):X\times \overline{P}_\rho \to X\times P$, where $\overline{P}_\rho:=\{y\in P: \|y\|_Y\leq \rho\}$.
	
	Assume that the following conditions are satisfied:
	\begin{enumerate}[(A)]
		\item \begin{enumerate}[(a)]
			\item $T_1$ is a uniformly order-restrictive nondecreasing contraction on $\overline{P}_\rho$ with respect to $\alpha$;
			\item $T_1(x,y)\preceq_X T_1(x, \bar y)$ for all $x\in X$ with $\alpha \preceq_X x$ and all $y,\bar y\in \overline{P}_\rho$ with $y\preceq_P\bar{y}$,
		\end{enumerate}
		\item  
		\begin{enumerate}[(a)]
			\item $T_2\bigl(X\times \overline{P}_\rho\bigr)$ is relatively compact in $Y$;
			\item There exist $\beta \in \overline{P}_{\rho/d}$ with $T_2(x,\beta)\preceq_P\beta$ for all $x\in X$ and $R\in (0, \rho)$ such that 
			\[B_Y[\beta, R]:=\{y\in Y:\|y-\beta\|_Y\leq R\}\subset P;\]
			\item $T_2(x,y)\preceq_P T_2(\bar x, \bar y)$ for $x,\bar x\in X$ with $x\preceq_X\bar x$ and 
			\[y,\bar y \in \left\{y\in P: y \preceq_P \beta \, \text{ and }\, \frac{R}{d}\leq \|y\|_Y\right\} \text{ with } y\preceq_P\bar y;\]
			\item There exists $r\in (0, \rho)$ with $r\neq R$ such that $T_2(x,y)\npreceq_P y$ if $\|y\|_Y=r$ for all $x\in X$.
		\end{enumerate}
	\end{enumerate}
	Then, the operator $T$ has at least a fixed point in $[\alpha)_X\times \bigl(\overline{P}_\rho \setminus\{0\}\bigr)$.
\end{theorem}

{\bf Proof.} Assumption $(A)$--$(a)$ guarantees, by virtue of Lemma~\ref{le3.1}, the existence of a continuous mapping $S:\overline{P}_\rho \to X$ such that $T_1(S(y),y)=S(y),$ for all $y\in\overline{P}_\rho$. Moreover, under assumption $(A)$--$(b)$, the map $S$ is nondecreasing. Indeed, for each fixed $y\in\overline{P}_\rho$, we have
\[S(y):=\lim_{n\to\infty}x_n(y),\]
where the sequence $\{x_n(y)\}_{n\in\mathbb N\cup\{0\}}$ is defined by \eqref{eq3.2}. Furthermore, for every $n\in\mathbb N$ and every $y\in\overline{P}_\rho$, we have $\alpha \preceq_X x_n(y)$. Let $y,\bar y\in\overline{P}_\rho$ be such that $y\preceq_P \bar y$. Then assumption $(A)$--$(b)$ together with $(A)$--$(a)$ (condition $(\mathcal C_1)$) yields, by induction, $x_n(y)\preceq_X x_n(\bar y),$ for all $ n\in\mathbb N$. Passing to the limit as $n\to\infty$, we obtain $S(y)\preceq_X S(\bar y),$ and therefore $S$ is nondecreasing.

Next, consider the operator $H(\cdot):=T_2(S(\cdot),\cdot):\overline{P}_\rho\to P$. As established in the previous arguments, assumption $(B)$--$(a)$ ensures that $H$ is compact. Moreover, assumptions $(B)$--$(b)$, $(B)$--$(c)$, and $(B)$--$(d)$, together with the fact that $S$ is nondecreasing, imply that $H$ satisfies the following properties:

\begin{enumerate}[$(i)$]
	\item there exist $\beta\in\overline{P}_{\rho/d}$ such that $	H(\beta)\preceq_P\beta$,
	and $R\in(0,\rho)$ satisfying $	B_Y[\beta,R]\subset P;$	
	\item $H$ is nondecreasing on the set
	\[
	\widetilde P
	=
	\left\{
	y\in P:
	y\preceq_P\beta
	\ \text{and}\
	\frac{R}{d}\leq \|y\|_Y
	\right\};
	\]
\item there exists $r\in(0,\rho)\setminus\{R\}$ such that $H(y)\npreceq_P y$ for all $y\in P$ with $\|y\|_Y=r$.
\end{enumerate}

Property~$(i)$ implies that if $y\in P$ satisfies $\|y\|_Y=R$, then $\beta-y\in B_Y[\beta,R]\subset P,$ and consequently $y\preceq_P\beta$. We now distinguish two cases:

\noindent Case 1.
Assume that there exists $\gamma\in P$ with $\|\gamma\|_Y=R$ such that $H(\gamma)\succeq_P\gamma$. Since $\gamma\preceq_P\beta$, and because the cone $P$ is normal, whenever $y\in P$ satisfies $\gamma\preceq_P y$, we have $R=\|\gamma\|_Y\leq d\,\|y\|_Y$. Hence,
\[
[\gamma,\beta]
:=
\{y\in P:\gamma\preceq_P y\preceq_P\beta\}
\subset \widetilde P,
\]
and therefore, by~$(ii)$, the operator $H$ is nondecreasing on $[\gamma,\beta]$. Since, in addition, $H(\beta)\preceq_P \beta$, the order interval $[\gamma,\beta]$ is invariant under $H$. Consequently, Schauder's fixed point theorem yields the existence of a fixed point $y^*\in [\gamma,\beta]$ of $H$.

\noindent Case 2. Assume that no such element $\gamma$ exists. Then $H(y)\nsucceq_P y$ for all $y\in P$ with $\|y\|_Y=R$. Consequently, property~$(iii)$ allows us to apply Krasnosel'ski\u{\i}'s fixed point theorem in cones, yielding the existence of a fixed point $y^*\in P_{r,R}:=\left\{y\in P:\min\{r,R\}< \|y\|_Y< \max\{r,R\}\right\}$ of the operator $H$.

Therefore, in either case, there exists $y^*\in\overline{P}_\rho\setminus\{0\}$ such that $T_2(S(y^*),y^*)=H(y^*)=y^*$. Defining $x^*:=S(y^*)$, the definition of $S$ yields $T_1(x^*,y^*)=x^*$, while the previous identity gives $T_2(x^*,y^*)=y^*$. Hence, $(x^*,y^*)\in[\alpha)_X\times\bigl(\overline{P}_\rho\setminus\{0\}\bigr)$ is a fixed point of $T$. \qed

\begin{remark}
	In Theorems~\ref{th3.1}, \ref{th3.2} and \ref{th3.3}, the assumptions in $(B)$ need only be imposed on $[\alpha)_X$ instead of on the whole space $X$. Precisely: if $(\mathcal C_1)$ and $(\mathcal C_3)$ hold, then $T_1(x,y)\succeq_X T_1(\alpha,y)\succeq_X\alpha$ for $x\in[\alpha)_X$, so $T_1$ maps $[\alpha)_X\times\Omega$ into $[\alpha)_X$; and $[\alpha)_X$ is closed since the order is closed, hence complete. The theorems can therefore be applied with $X$ replaced by $[\alpha)_X$. This is how the remark is used in Theorem~\ref{th_Ham} below.
\end{remark}

\subsection{Hybrid fixed point theorems with a nonincreasing order-restrictive contractive component}

In analogy with the notion introduced in the previous section, we define here a nonincreasing order-restrictive contractive behavior for the first component of an operator acting on a product space. Informally, this terminology refers to the first component satisfying the assumptions of the main results in~\cite{NR2007}. The precise definition is given below.

\begin{definition}
Let $(X,\preceq_X,d_X)$ be a partially ordered complete metric space and let $(Y,d_Y)$ be a metric space. Let $T=(T_1,T_2):X\times Y\to X\times Y$ be a continuous mapping, let $\Omega\subset Y$, and let $\alpha\in X$.

We say that the first component $T_1$ is a \emph{uniformly order-restrictive nonincreasing contraction on $\Omega$ with respect to $\alpha$} if the following conditions are satisfied:
	\begin{enumerate}[$(\mathcal{C}_1^*)$]
		\item  $T_1(x,y)\succeq_X T_1(\bar x, y)$ for all $y\in \Omega$ and all $x,\bar x\in X$ with
		$ x\preceq_X \bar x$.
		
		\item There exists $L\in[0,1)$ such that
		\[
		d_X\bigl(T_1(x,y),T_1(\bar x, y)\bigr)
		\le L\, d_X(x,\bar x), \, \text{	for all $y\in \Omega$ and $x,\bar x\in X$ satisfying
			$x\preceq_X \bar x$.}
		\]
		\item $	\alpha \preceq_X T_1(\alpha, y)$ or $T_1(\alpha, y) \preceq_X \alpha$, for all $y\in \Omega$.
	\end{enumerate}
\end{definition}

\begin{remark}
Observe that, unlike conditions $(\mathcal{C}_1)$ and $(\mathcal{C}_2)$ of Definition~\ref{def3.1}, conditions $(\mathcal{C}_1^*)$ and $(\mathcal{C}_2^*)$ are required to hold for ordered pairs of elements in the entire space $X$, rather than only for those lying above the reference element $\alpha$ with respect to the order relation of $X$. Moreover, condition $(\mathcal{C}_3^*)$ is more flexible than $(\mathcal{C}_3)$, as it allows $\alpha$ to act either as a lower bound or as an upper bound.
\end{remark}

Proceeding as in the previous section, we establish the existence of a continuous map yielding hybrid results, assuming that the first component of the operator is a uniformly order-restrictive nonincreasing contraction.

\begin{lemma}
	\label{le3.2}
	Let $(X,\preceq_X,d_X)$ be a partially ordered complete metric space, let $(Y,d_Y)$ be a metric space, and let $T=(T_1,T_2):X\times Y\to X\times Y$ be a continuous mapping. Assume that there exist $\Omega\subset Y$ and $\alpha\in X$ for which $T_1$ is a uniformly order-restrictive nonincreasing contraction on $\Omega$ with respect to $\alpha$.
	
	Then there exists a continuous map $S:\Omega\to X$ such that, for all $y\in \Omega$,
	the point $S(y)$ is a fixed point of the map $T_1(\cdot, y)$; that is, $T_1(S(y), y)=S(y)$.
\end{lemma}

{\bf Proof.} A careful inspection of the proof of Lemma~\ref{le3.1} shows that, although the monotonicity of the sequence $\{x_n(y)\}_{n\in\mathbb{N}\cup\{0\}}$ cannot be ensured for each $y\in\Omega$, the nonincreasing character of $T_1$ guarantees that every term is comparable with its adjacent iterates. More precisely, under condition $(\mathcal{C}_3^*)$, one has
\[
x_{2n-1}\succeq_X x_{2n} \preceq_X x_{2n+1},
\qquad \text{if } \alpha \preceq_X T_1(\alpha,y)
\text{ for all } y\in\Omega,
\]
whereas
\[
x_{2n-1}\preceq_X x_{2n}  \succeq_X x_{2n+1},
\qquad \text{if } T_1(\alpha,y) \preceq_X \alpha
\text{ for all } y\in\Omega.
\]

Consequently, condition $(\mathcal{C}_2^*)$ can still be applied to obtain \eqref{eq3.4} for every $y\in\Omega$ and every $n\in\mathbb{N}$, exactly as before. The remainder of the argument is also identical to that of Lemma~\ref{le3.1}, and the conclusion follows.  \qed

As a consequence, the existence theory developed in the previous section extends to the case of order-restrictive nonincreasing contractions. The precise formulation is given in the following remark.

\begin{remark}
	The conclusions of Theorems~\ref{th3.1}, \ref{th3.2}, and \ref{th3.3} remain valid if, in assumption $(A)$, the monotonicity requirement on the first component is replaced by its nonincreasing counterpart. In this case, the corresponding fixed point is localized in the sets $X\times D$, $X\times \bigl(U_2\setminus \overline{U}_1\bigr)$, and $X\times \bigl(\overline{P}_\rho \setminus\{0\}\bigr)$, respectively.
\end{remark}

\section{Application to Hammerstein systems}

Consider the following system of Hammerstein type equations
\begin{equation}\label{eq_Ham}
	\begin{array}{r}
		u(t)=\displaystyle\int_{0}^{1} k_1(t,s)f(s,u(s),v(s))\,ds:=T_1(u,v)(t), \\[0.3cm]
		v(t)=\displaystyle\int_{0}^{1} k_2(t,s)g(s,u(s),v(s))\,ds:=T_2(u,v)(t),
	\end{array}
\end{equation}
where $I:=[0,1]$ and the following assumptions are satisfied:
\begin{enumerate}
	\item[$(\mathcal{H}_1)$] the kernels $k_1,k_2:I^2\rightarrow\mathbb{R}_+$ are continuous ($\mathbb{R}_+:=[0,\infty)$);
	\item[$(\mathcal{H}_2)$] there exist an interval $[a,b]\subset I$, a function $\Phi_2:I\rightarrow\mathbb{R}_+$, $\Phi_2\in L^1(I)$,
	and a constant $c_2\in (0,1]$ satisfying
	\[\begin{array}{rll}
		k_2(t,s)&\leq \Phi_2(s)  & \quad \text{for all } t,s\in I, \\ c_2\,\Phi_2(s)&\leq k_2(t,s) & \quad \text{for all } t\in[a,b], \ s\in I;
	\end{array}\]
	\item[$(\mathcal{H}_3)$] the functions $f,g:I\times\mathbb{R}_+^2\rightarrow\mathbb{R}_+$ are continuous.
\end{enumerate}	

In order to apply the theory in Section \ref{sec3.1}, let us consider the Banach space of continuous functions $X=Y=\mathcal{C}(I)$ endowed with the usual maximum norm $\left\|w\right\|_{\infty} =\max_{t\in I}\left|w(t)\right|$ and the cones 
\begin{align*} 
	K_1=\left\{w\in \mathcal{C}(I)\,:\,w(t)\geq 0 \text{ for all } t\in I \right\} \text{ and }
	K_2=\left\{w\in K_1\,: \min_{t\in[a,b]}w(t)\geq c_2\left\|w\right\|_{\infty} \right\}.
\end{align*}
We endow $X$ with the partial order induced by the cone $K_1$. That is, for $w,\bar w\in\mathcal C(I)$, $w\preceq_{K_1}\bar w$ if, and only if, $w(t)\leq \bar w(t),$ for all $ t\in I$.

Under assumptions $(\mathcal{H}_1)$--$(\mathcal{H}_3)$, it follows from standard arguments (see, for instance,~\cite{fig_tojo,Inf}) that the operator $T:=(T_1,T_2)$ maps the cone $K:=K_1\times K_2$ into itself and is completely continuous. Indeed, if $(\tilde u,\tilde v)=T(u,v)$ and $t\in[a,b]\subset I$, then
\begin{multline*}	
	\tilde v(t)=\int_0^1k_2(t,s)g(s,u(s),v(s))ds\underset{H_2}{\ge}c_2\int_0^1{\Phi_2}(s)g(s,u(s),v(s))ds\\
	\underset{H_2}{\ge}c_2\int_0^1 k_2(t',s)g(s,u(s),v(s))ds=c_2 \tilde v(t'), \quad \forall t\in[a,b],\,\,\forall t'\in[0,1].
\end{multline*}
It is straightforward to check the first component. The compactness of the operator $T$ follows by a direct application of the Arzel\`{a}-Ascoli theorem.

Given $\rho_1,\rho_2>0$ with $\rho_1\neq \rho_2$ and $\alpha\in\mathcal C(I)$, we shall use the following notation
\[\rho_m:=\min\{\rho_1,\rho_2\},\quad  \rho_M:=\max\{\rho_1,\rho_2\},\quad  \alpha_m:= \min_{t\in[0,1]}\alpha(t) \quad\text{ and } \quad \alpha_M:=\max_{t\in[0,1]}\alpha (t).\]

We are in a position to establish an existence result for the system of Hammerstein type equations \eqref{eq_Ham} as a consequence of our main Theorem \ref{th3.2}.

\begin{theorem}\label{th_Ham}
	Assume that conditions $(\mathcal{H}_1)$--$(\mathcal{H}_3)$ are fulfilled. Moreover, suppose that there exist positive numbers $\rho_1,\rho_2>0$, with $\rho_1\neq \rho_2$, and $\alpha\in K_1$ such that
	\begin{enumerate}
		\item[$(\mathcal{H}_4)$] for each $t\in[0,1]$ and $v\in[0,\rho_M]$, the function $f(t,\cdot, v)$ is nondecreasing in $[\alpha_m,\infty)$;
		\item[$(\mathcal{H}_5)$] there exists a continuous function $\overline{f}:I\rightarrow\mathbb{R}_+$ such that
		\[|f(t,u,v)-f(t,\tilde u,v)|\leq \overline{f}(t)|u-\tilde u| \text{ on } [0,1]\times[\alpha_m, \infty)\times [0,\rho_M]\]
		and
		\[\tilde L:=\max_{t\in[0,1]}\int_{0}^{1}k_1(t,s)\overline{f}(s)\,ds < 1;  \]
		\item[$(\mathcal{H}_6)$] there exists a continuous function $\underline{f}:[a,b]\rightarrow\mathbb{R}_+$ such that
		\[\underline{f}(t)\leq f(t,\alpha(t),v), \quad (t,v)\in[a,b]\times[c_2\rho_m, \rho_M] \]
		and
		\[\int_{a}^{b}k_1(t,s)\underline{f}(s)\,ds\geq \alpha(t) \text{ on } [0,1];  \]
		
		\item[$(\mathcal{H}_7)$] there exists a continuous function $\underline{g}:[a,b]\rightarrow\mathbb{R}_{+}$ such that
        \begin{equation}\label{h7a}
          \underline{g}(t)\leq g(t,u,v) \text{ on } [a,b]\times [\alpha_m,\infty) \times [c_2\rho_1,\rho_1]  
        \end{equation}
		and 
				\begin{equation}
			\label{h7b}
			\max_{t\in[0,1]}\int_{a}^{b}k_2(t,s)\underline{g}(s)\,ds\geq \rho_1;
		\end{equation}
		
		\item[$(\mathcal{H}_8)$] there exists a continuous function $\overline{g}:I\rightarrow\mathbb{R}_{+}$ such that
        \begin{equation}\label{h8a}
          g(t,u,v)\leq \overline{g}(t) \text{ on } [0,1]\times[\alpha_m,\infty)\times[0,\rho_2]  
        \end{equation}
		and
		\begin{equation}
			\label{h8b}
		\max_{t\in [0,1]}\int_{0}^{1}k_2(t,s)\overline{g}(s)\,ds\leq \rho_2; 
	\end{equation}
	\end{enumerate} 	
	Then the system \eqref{eq_Ham} has at least one solution $(u,v)\in K$ such that $\alpha\preceq_{K_1} u$ and $\rho_m\leq \|v\|_\infty\leq\rho_M$.
\end{theorem}

{\bf Proof.} Suppose that $\rho_1<\rho_2$ and consider the integral operator $T=(T_1,T_2):K_1\times (\overline{K}_2)_{\rho_1,\rho_2}\rightarrow K$ where $(\overline{K}_2)_{\rho_1,\rho_2}:=\{v\in K_2: \rho_1\leq\|v\|_\infty\leq \rho_2\}$. Let us apply Theorem \ref{th3.2} in order to obtain a positive solution for the system \eqref{eq_Ham}.

First, we show that $T_1$ is a uniformly order-restrictive nondecreasing contraction on $(\overline{K}_2)_{\rho_1,\rho_2}$ with respect to $\alpha$. Let $v\in (\overline{K}_2)_{\rho_1,\rho_2}$ and let $u,\tilde u\in K_1$ be such that $\alpha \preceq_{K_1} u\preceq_{K_1} \tilde u$. Then $\alpha_m\leq \alpha(t)\leq u(t)\leq \tilde u(t)$ and $0\leq v(t)\leq \rho_2$ for every $t\in I$. Therefore, condition $(\mathcal{H}_4)$ yields
\[
T_1(u,v)(t)=\int_{0}^{1}k_1(t,s)f(s,u(s),v(s))\,ds
\leq
\int_{0}^{1}k_1(t,s)f(s,\tilde u(s),v(s))\,ds
=T_1(\tilde u,v)(t),
\]
for all $t\in[0,1]$. Consequently, $T_1(u,v)\preceq_{K_1}T_1(\tilde u,v)$ and thus condition $(\mathcal{C}_1)$ of Definition~\ref{def3.1} is satisfied.

Furthermore, by condition $(\mathcal{H}_5)$, we have
\begin{equation}
	\label{eq4.6}
\begin{aligned}
	\|T_1(u,v)-T_1(\tilde u,v)\|_\infty
	&=
	\max_{t\in[0,1]}
	\left|
	\int_{0}^{1}
	k_1(t,s)
	\bigl(
	f(s,u(s),v(s))
	-
	f(s,\tilde u(s),v(s))
	\bigr)
	\,ds
	\right| \\
	&\leq
	\max_{t\in[0,1]}
	\int_{0}^{1}
	k_1(t,s)
	|f(s,u(s),v(s))-f(s,\tilde u(s),v(s))|
	\,ds \\
	&\leq
	\max_{t\in[0,1]}
	\int_{0}^{1}
	k_1(t,s)\overline{f}(s)|u(s)-\tilde u(s)|
	\,ds \\
	&\leq
	\max_{t\in[0,1]}
	\int_{0}^{1}
	k_1(t,s)\overline{f}(s)\,ds\, 	\|u-\tilde u\|_\infty \\
	&= \widetilde L\,\|u-\tilde u\|_\infty.
\end{aligned}
\end{equation}
Hence, condition $(\mathcal{C}_2)$ of Definition~\ref{def3.1} is satisfied as well.

Finally, let $v\in (\overline{K}_2)_{\rho_1,\rho_2}$. Since $c_2\rho_1\leq v(t)\leq \rho_2$ for $ t\in [a,b]$,  condition $(\mathcal{H}_6)$ yields
\[
	T_1(\alpha,v)(t)=
	\int_{0}^{1} k_1(t,s)f(s,\alpha(s),v(s))\,ds\geq\int_{a}^{b} k_1(t,s)f(s,\alpha(s),v(s))\,ds\geq
	\int_{a}^{b} k_1(t,s)\underline{f}(s)\,ds\geq
	\alpha(t),
\]
for every $t\in I$. Therefore, $\alpha\preceq_{K_1}T_1(\alpha,v)$ and condition $(\mathcal{C}_3)$ of Definition~\ref{def3.1} follows. We conclude that $T_1$ is a uniformly order-restrictive nondecreasing contraction on $(\overline{K}_2)_{\rho_1,\rho_2}$ with respect to $\alpha$, as claimed. We have thus verified condition $(A)$ of Theorem~\ref{th3.2}.

It remains to verify the condition on the second component. More precisely, under the assumption $\rho_1<\rho_2$, we need to check condition $(B)$--$(a^\star)$ with $U_i=(K_2)_{\rho_i}:=\{v\in K_2:\|v\|_\infty<\rho_i\}$, $i=1,2$.

We first show that
\begin{equation}
	\label{eq4.7}
	\|T_2(u,v)\|_\infty\geq\|v\|_\infty
	\quad\text{for every }(u,v)\in K
	\text{ such that }
	\alpha\preceq_{K_1}u
	\text{ and }
	\|v\|_\infty=\rho_1.
\end{equation}
Indeed, let $(u,v)\in K$ be such that $\alpha\preceq_{K_1} u$ and $\|v\|_\infty=\rho_1$. Then $\alpha_m\leq \alpha(t)\leq u(t)$ for all $t\in I$ and $c_2\rho_1\leq v(t)\leq \rho_1$ for all $t\in[a,b]$. Therefore, for every $t\in I$, condition $(\mathcal{H}_7)$ gives
\[
\begin{aligned}
	\| T_2(u,v)\|_\infty=\max_{t\in[0,1]}\int_0^1 k_2(t,s)\,g(s,u(s), v(s))\,ds&\geq\max_{t\in[0,1]}\int_a^b k_2(t,s)\,g(s,u(s),v(s))\,ds\\
	& \geq \max_{t\in[0,1]}\int_a^b k_2(t,s)\,\underline g(s)\,ds\geq\rho_1=\|v\|_\infty.
\end{aligned}
\]
Hence, \eqref{eq4.7} follows.

We next verify that
\begin{equation}
	\label{eq4.8}
	\|T_2(u,v)\|_\infty\leq\|v\|_\infty
	\quad\text{for every }(u,v)\in K
	\text{ such that }
	\alpha\preceq_{K_1}u
	\text{ and }
	\|v\|_\infty=\rho_2.
\end{equation}
Let $(u,v)\in K$ be such that $\alpha\preceq_{K_1} u$ and $\|v\|_\infty=\rho_2$. We have $\alpha_m\leq \alpha(t)\leq  u(t)$ and $0\leq  v(t)\leq \rho_2$ for all $t\in I$. Therefore, condition $(\mathcal{H}_8)$ implies that
\[
\begin{aligned}
	\| T_2(u,v)\|_\infty=\max_{t\in[0,1]}\int_0^1 k_2(t,s)\,g(s,u(s), v(s))\,ds\leq \max_{t\in[0,1]}\int_0^1 k_2(t,s)\,\overline g(s)\,ds\leq\rho_2=\|v\|_\infty.
\end{aligned}
\]
for every $t\in I$. Thus, \eqref{eq4.8} holds and, when combined with \eqref{eq4.7}, yields condition $(B)$--$(a^\star)$ of Theorem~\ref{th3.2}.

In conclusion, Theorem \ref{th3.2} ensures that the operator $T$ has at least one fixed point localized in the set $[\alpha)_{K_1}\times (\overline{K}_2)_{\rho_1,\rho_2}$. Finally, note that if $\rho_2<\rho_1$, the proof is analogous. \qed

\begin{remark}
	\label{re4.1}
\begin{enumerate}[$(i)$]
	\item Observe that \eqref{eq4.6} holds not only for elements $u,\tilde u\in K_1$ satisfying $\alpha\preceq_{K_1}u\preceq_{K_1}\tilde u$, but, in fact, for any $u,\tilde u\in K_1$ such that $\alpha_m\leq u_m$ and $\alpha_m\leq \tilde u_m$. Consequently, $T_1(\cdot,v)$ is contractive on $[\tilde \alpha_m)_{K_1}$ with a contraction constant independent of $v\in(\overline K_2)_{\rho_1,\rho_2}$, where $\tilde \alpha_m$ denotes the constant function in $\mathcal C(I)$ taking the value $\alpha_m$. 
	
	\item If $\alpha_m\neq 0$, then both components of the solution are nontrivial, i.e., distinct from the zero function. If, instead, $\alpha_m=0$, condition $(\mathcal{H}_5)$ ensures that $T_1(\cdot,v)$ is contractive on the whole cone $K_1$, with a contraction constant independent of $v\in(\overline K_2)_{\rho_1,\rho_2}$. Consequently, Theorem~\ref{th2.2} applies, and the assumptions $(\mathcal{H}_4)$ and $(\mathcal{H}_6)$ may be omitted from the preceding result.
\end{enumerate}
\end{remark}

The following result is stated as a corollary in light of Remark~\ref{re4.1} $(ii)$. It follows directly from Theorem~\ref{th2.2}, and its proof is similar to that of the previous theorem.

\begin{corollary}
	\label{cor4.1}
Assume that conditions $(\mathcal{H}_1)$--$(\mathcal{H}_3)$ are satisfied. Moreover, suppose that there exist positive numbers $\rho_1,\rho_2>0$, with $\rho_1\neq \rho_2$, such that conditions $(\mathcal{H}_5)$, $(\mathcal{H}_7)$, and $(\mathcal{H}_8)$ hold with $\alpha_m=0$. Then system \eqref{eq_Ham} admits at least one solution $(u,v)\in K$ such that $\rho_m \leq \|v\|_\infty \leq \rho_M$.
\end{corollary}

As an illustrative example, we study the existence of positive solutions for the following system of second-order equations
\begin{equation}\label{syst_2or}
	\begin{array}{r}
		u''(t)+f(t,u(t),v(t))=0, \quad t\in[0,1], \\[0.3cm]
		v''(t)+g(t,u(t),v(t))=0, \quad t\in[0,1],
	\end{array}
\end{equation}
subject to the boundary conditions
\begin{equation}\label{BCs}
	u'(0)=u(1)+u'(1)=0=v(0)=v(1).
\end{equation}

The system \eqref{syst_2or}--\eqref{BCs} admits an equivalent formulation as a system of integral equations of the form \eqref{eq_Ham}, where $k_1$ and $k_2$ are the Green's functions associated with the corresponding boundary value problems. Explicitly, they are given by
\[
k_1(t,s)=
\begin{cases}
	2-t, & s\leq t,\\
	2-s, & s>t,
\end{cases}
\quad \text{ and } \quad 
k_2(t,s)=
\begin{cases}
	(1-t)s, & s\leq t,\\
	t(1-s), & s>t.
\end{cases}
\]

It is well known (see, for instance,~\cite{Inf}) that the Green's function $k_2$ satisfies condition $(\mathcal{H}_{2})$ when we take $\Phi_2(s)=s(1-s)$, for all $s\in I$, $[a,b]=[1/4,3/4]$ and $c_2=1/4.$

\begin{example}\label{ex1}
	Consider the system \eqref{syst_2or}--\eqref{BCs} with the nonlinearities 
	\[f(t,u,v)=t \,(2+\sin v) \left(\pi +\frac{\sqrt{u}}{2}\right), \quad g(t,u,v)=t\,(2+\sin u)(\sqrt{v}+v^2). \]
    Consider $\alpha(t)=3/4$ for all $t \in I$, which implies that $\alpha_m=\alpha_M=3/4$.
    For any fixed $\rho_1$ and $\rho_2$, a straightforward computation shows that conditions \eqref{h7a} and \eqref{h8a} are satisfied by taking
	\begin{gather*}
    \underline{g}(t)=\left(\frac{\sqrt{\rho_1}}{2}+\frac{\rho_1^2}{16}\right)t,
	\qquad t\in\left[1/4,3/4\right],\\
    \overline{g}(t)=3\bigl(\sqrt{\rho_2}+\rho_2^2\bigr)t,\qquad t\in I.
	\end{gather*}
	On the other hand, conditions $(\mathcal{H}_4)$, $(\mathcal{H}_5)$, and $(\mathcal{H}_6)$ are satisfied for all $v\in\mathbb{R}_+$ by taking, for $(\mathcal{H}_5)$ and $(\mathcal{H}_6)$,
    \begin{gather*}
        \underline{f}(t)=\bigl(\pi+\tfrac{\sqrt3}{4}\bigr)t,\qquad t\in [1/4,3/4],\\
        \overline{f}(t)=\frac{\sqrt3}{2}t, \qquad t\in I.
    \end{gather*}
    Indeed, for $u,\tilde u\ge 3/4$ one has $|\sqrt u-\sqrt{\tilde u}|\le |u-\tilde u|/\sqrt3$, which gives $(\mathcal H_5)$; moreover, since $k_1(t,s)\ge1$ for all $t,s\in I$, we get $\int_{1/4}^{3/4}k_1(t,s)\underline f(s)\,ds\ge \frac{1}{4}\bigl(\pi+\frac{\sqrt3}{4}\bigr)\ge\frac34$, which gives $(\mathcal H_6)$. In this case, the corresponding Lipschitz constant is $\widetilde L=\frac{\sqrt3}{2}\cdot\frac23=1/\sqrt3<1$.
	In order to find the admissible values of $\rho_1$ and $\rho_2$, set
	\[
	\delta:=\max_{t\in I}\int_{1/4}^{3/4}k_2(t,s)\,s\,ds=\frac{7}{72}\sqrt{\frac{7}{24}}-\frac{1}{192}\approx0.047298,\qquad \eta:=\max_{t\in I}\int_{0}^{1}k_2(t,s)\,s\,ds=\frac{1}{9\sqrt3}\approx0.064150.
	\]
	Then \eqref{h7b} and \eqref{h8b} hold iff
	\[
	\delta\left(\frac{1}{2\sqrt{\rho_1}}+\frac{\rho_1}{16}\right)\ge1\qquad\text{and}\qquad 3\eta\left(\frac{1}{\sqrt{\rho_2}}+\rho_2\right)\le1,
	\]
	respectively. Both their associated equations have exactly two positive roots, which we denote by $\rho_{1,1}<\rho_{1,2}$ and $\rho_{2,1}<\rho_{2,2}$, respectively. Numerically,
	\[
	\rho_{1,1}\approx0.00055927,\quad \rho_{1,2}\approx337.848,\quad \rho_{2,1}\approx0.037579,\quad \rho_{2,2}\approx4.73668.
	\]
	Consequently, $(\mathcal H_7)$ holds iff $\rho_1\le\rho_{1,1}$ or $\rho_1\ge\rho_{1,2}$, and $(\mathcal H_8)$ holds iff $\rho_{2,1}\le\rho_2\le\rho_{2,2}$. Applying Theorem~\ref{th_Ham} with $(\rho_1,\rho_2)=(\rho_{1,1},\rho_{2,1})$ and with $(\rho_1,\rho_2)=(\rho_{1,2},\rho_{2,2})$, we conclude that the system \eqref{syst_2or}--\eqref{BCs} admits at least two solutions, $(\bar u,\bar v)$ and $(\tilde u,\tilde v)$, such that $\bar u_m\ge3/4$, $\tilde u_m\ge3/4$ and
	\[
	\rho_{1,1}\le\|\bar v\|_\infty\le\rho_{2,1},\qquad \rho_{2,2}\le\|\tilde v\|_\infty\le\rho_{1,2}.
	\]
	The two solutions are distinct because $\rho_{2,1}<\rho_{2,2}$. Note that both components of each of the above solutions are nontrivial.
	\begin{figure}[h!]
		\centering
		\includegraphics[width=0.85\textwidth]{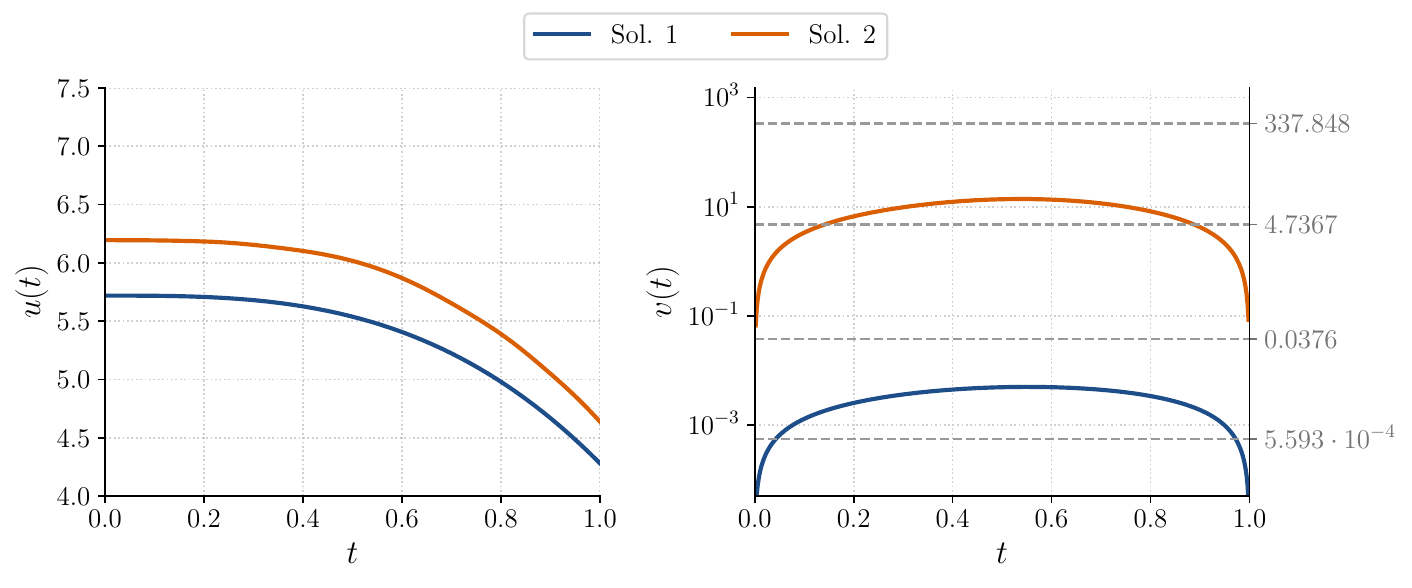}
		\caption{Numerical solutions for Example \ref{ex1}: $\bar u(t),\tilde u(t)$ (left) and $\bar v(t),\tilde v(t)$ in logarithmic scale (right).}
		\label{fig:ex41_combined}
	\end{figure}
\end{example}

Observe that, in the previous example, Corollary~\ref{cor4.1} cannot be applied due to the presence of the square-root term in the nonlinearity $f$. Indeed, this term prevents condition $(\mathcal{H}_5)$ from being satisfied with $\alpha_m=0$, since the required Lipschitz condition fails in a neighborhood of the origin. Nevertheless, Corollary~\ref{cor4.1} can also be used to establish the existence of solutions for the system \eqref{syst_2or}--\eqref{BCs} in situations where Theorem~\ref{th_Ham} is not applicable, as illustrated by the following example.
\begin{example}\label{ex2}
Consider the system \eqref{syst_2or}--\eqref{BCs} with the nonlinearities 
	\[f(t,u,v)=t \,(2+\sin v) \left(1+\frac{\cos u}{3}\right), \quad g(t,u,v)=t\,(2+\sin u)(\sqrt{v}+v^2). \]
	
The second nonlinearity is the same as in the previous example. Consequently, conditions $(\mathcal{H}_7)$ and $(\mathcal{H}_8)$ are satisfied for all $u\in\mathbb{R}_+$ (that is, with $\alpha_m=0$) by taking the same values of $\rho_1$ and $\rho_2$, as well as the same functions $\underline g$ and $\overline g$, as in the previous example; in particular, the roots $\rho_{i,j}$ are the same.

As for the first nonlinearity, observe that, for every $(t,v)\in(0,1]\times\mathbb{R}_+$, the function $f(t,\cdot,v)$ is not monotone on any interval of the form $[c,\infty)$ with $c\ge0$. Therefore, condition $(\mathcal{H}_4)$ cannot be satisfied, and hence Theorem~\ref{th_Ham} is not applicable. However, since $|\cos u-\cos \bar u|\le|u-\bar u|$ and $2+\sin v\le3$, we have
\[
|f(t,u,v)-f(t,\bar u,v)|
\leq
t\,|u-\bar u|, \text{ on } [0,1]\times\mathbb{R}_+^2,
\]
and
\[
\widetilde L:=
\max_{t\in[0,1]}
\int_0^1 k_1(t,s)\,s\,ds
=\max_{t\in[0,1]}\left(\frac23-\frac{t^3}{6}\right)=\frac{2}{3}
<1.
\]
Hence, condition $(\mathcal{H}_5)$ holds on $\mathbb{R}_+$ with $\overline f(t)=t,
\, t\in I.$ Therefore, Corollary~\ref{cor4.1} ensures the existence of at least two solutions $(\bar u,\bar v)$ and $(\tilde u,\tilde v)$ in $K$ such that $\rho_{1,1}\le\|\bar v\|_\infty\le\rho_{2,1}$ and $\rho_{2,2}\le\|\tilde v\|_\infty\le\rho_{1,2}$.

\begin{figure}[h!]
	\centering
	\includegraphics[width=0.85\textwidth]{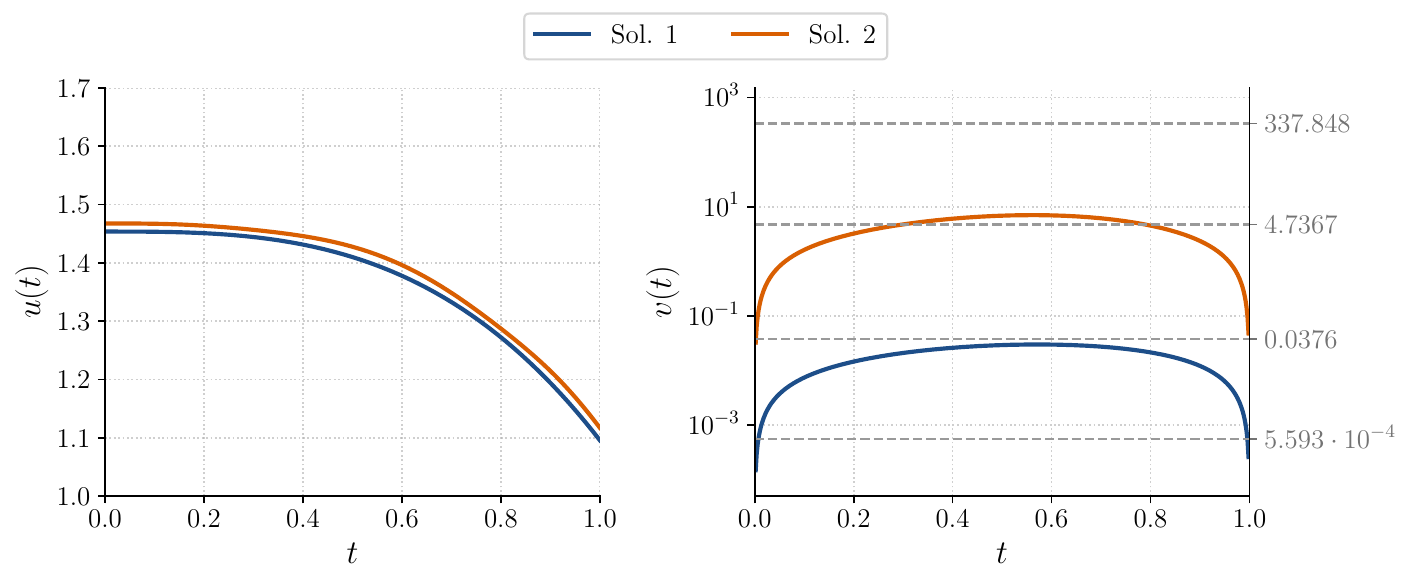}
	\caption{Numerical solutions for Example \ref{ex2}: $\bar u(t),\tilde u(t)$ (left) and $\bar v(t),\tilde v(t)$ in logarithmic scale (right).}
	\label{fig:ex42_combined}
\end{figure}
\end{example}

	In order to illustrate the existence and localization results provided by Examples \ref{ex1} and \ref{ex2}, approximate solutions of the boundary value problem \eqref{syst_2or}--\eqref{BCs} were computed numerically (Figures \ref{fig:ex41_combined} and \ref{fig:ex42_combined}). To this end, the equivalent Hammerstein system \eqref{eq_Ham}, with the Green's functions $k_1$ and $k_2$ given above, was discretized on the uniform partition $t_i=i/N$, $i=0,\dots,N$, of $[0,1]$ with $N=500$ subintervals, and the integrals were approximated by the composite trapezoidal rule. This yields the nonlinear algebraic system of dimension $2(N+1)$
	\[
	u_i=\sum_{j=0}^{N}\omega_j\,k_1(t_i,t_j)\,f(t_j,u_j,v_j),\qquad v_i=\sum_{j=0}^{N}\omega_j\,k_2(t_i,t_j)\,g(t_j,u_j,v_j),\qquad i=0,\dots,N,
	\]
	where $\omega_0=\omega_N=1/(2N)$ and $\omega_j=1/N$ otherwise. This system was solved with the nonlinear solver \texttt{scipy.optimize.root} (hybrid Powell method) of the \textsc{SciPy} library, starting from different initial approximations, chosen within the localization regions given by the theory, in order to obtain the two solutions.

\section*{Acknowledgements}
The authors are grateful to Jorge Rodr\'iguez-L\'opez for following the development of this work closely. L. M. Fern\'andez-Pardo wishes to thank G. Infante for his kind hospitality at the Università della Calabria, as well as for arranging her academic visits to Reggio Calabria and Amantea.
G.~Infante and G. A. Veltri are members  of the Gruppo Nazionale per l'Analisi Matematica, la Probabilit\`a e le loro Applicazioni (GNAMPA) of the Istituto Nazionale di Alta Matematica (INdAM), of the UMI Group TAA and of the ``The Research Italian network on Approximation (RITA)''.

\section*{Funding}
L. M. Fern\'andez-Pardo acknowledges the financial support of the Spanish Ministry of Science, Innovation and Universities (Grant reference FPU24/01545).
G.~Infante has been partially supported by the GNAMPA.

\section*{Conflicts of interest}
The authors declare no conflict of interest.

\section*{Contribution statement}
All authors contributed equally to this manuscript.

\section*{Use of AI-assisted technologies}
All mathematical ideas, results, and proofs in this manuscript were conceived and developed entirely by the authors. During the revision of the manuscript, AI-assisted tools were used to check the text for mathematical consistency, as well as to assist with the script used to generate the figures, with full mathematical and numerical verification performed by the authors.

\end{document}